\documentclass[11pt, a4paper]{article}

\usepackage{array}
\newcolumntype{"}{@{\hskip\tabcolsep\vrule width 1pt\hskip\tabcolsep}}

\makeatother

\usepackage{epsfig}
\usepackage{subfigure}
\usepackage{amssymb}
\usepackage{amsthm}%% The amsthm package provides extended theorem environments
\usepackage{mathrsfs}
\usepackage{hhline}
\usepackage{longtable}
\usepackage{amsmath}
\usepackage{float}
\usepackage{multicol}
\usepackage{multirow}
\usepackage{cite}
\usepackage{enumerate}
\usepackage{xcolor}
\usepackage{caption}
\usepackage{tabu}
\usepackage{url}

\def\ms{\medskip}
\def\nt{\noindent}

\definecolor{vividviolet}{rgb}{0.62, 0.0, 1.0}

\def\rsq{\hspace*{\fill}$\Box$\medskip}

\newtheoremstyle{de}%name
  {10pt}          % space above
  {10pt}  % space below
  {\rm}  % bofy font
  {}%{\parindent}     % ident - empty=no indent,  \parindent= paragraph indent
  {\bf}  % thm head font
  {. }    % punctuation after thm head
  { }    % space after thm head: `` ``=normal \newline=linebreak
  {}     % thm head specification
\theoremstyle{de}

\newtheorem{example}{Example}[section]

\newtheorem{problem}{Problem}[section]

\newtheoremstyle{theorem}%name
  {10pt}          % space above
  {10pt}  % space below
  {\it}  % bofy font
  {}%{\parindent}     % ident - empty=no indent,  \parindent= paragraph indent
  {\bf}  % thm head font
  {. }    % punctuation after thm head
  { }    % space after thm head: `` ``=normal \newline=linebreak
  {}     % thm head specification
\theoremstyle{theorem}
\newtheorem{theorem}{Theorem}[section]
\newtheorem{lemma}[theorem]{Lemma}%[section]

\newtheorem{corollary}[theorem]{Corollary}%[section]
\newtheorem{remark}{Remark}[section]

\newtheorem{conjecture}{Conjecture}[section]

\numberwithin{equation}{section}

\def\a{\alpha}

\graphicspath{%
    {converted_graphics/}% inserted by PCTeX
    {/}% inserted by PCTeX
}

\begingroup\makeatletter\ifx\SetFigFont\undefined%
\gdef\SetFigFont#1#2#3#4#5{%
  \reset@font\fontsize{#1}{#2pt}%
  \fontfamily{#3}\fontseries{#4}\fontshape{#5}%
  \selectfont}%
\fi\endgroup%

\usepackage[mathlines]{lineno}
\modulolinenumbers[2]
\newcommand*\patchAmsMathEnvironmentForLineno[1]{%
\expandafter\let\csname old#1\expandafter\endcsname\csname #1\endcsname  \expandafter\let\csname oldend#1\expandafter\endcsname\csname end#1\endcsname  \renewenvironment{#1}%
{\linenomath\csname old#1\endcsname}%
{\csname oldend#1\endcsname\endlinenomath}}%
\newcommand*\patchBothAmsMathEnvironmentsForLineno[1]{%
\patchAmsMathEnvironmentForLineno{#1}%
\patchAmsMathEnvironmentForLineno{#1*}}%
\AtBeginDocument{%
\patchBothAmsMathEnvironmentsForLineno{equation}%
\patchBothAmsMathEnvironmentsForLineno{align}%
\patchBothAmsMathEnvironmentsForLineno{flalign}%
\patchBothAmsMathEnvironmentsForLineno{alignat}%
\patchBothAmsMathEnvironmentsForLineno{gather}%
\patchBothAmsMathEnvironmentsForLineno{multline}%
}

\begin{document}
%\UseRawInputEncoding
\baselineskip18truept
\normalsize
\begin{center}
{\mathversion{bold}\Large \bf Cut-and-merge constructions for graphs with small local antimagic (total) chromatic number II: Graphs with pendant vertices}

\bigskip
{\large  Gee-Choon Lau}\\

\medskip

\emph{Independent Researcher }\\
\emph{85000, Johor, Malaysia.}\\
\emph{ORCID: https://orcid.org/0000-0002-9777-6571}\\
\emph{geeclau@yahoo.com}\\

\end{center}

\begin{abstract}
Let $G = (V, E)$ be a simple and loopless graph of order $p$ and size $q$. A bijection $h : V(G) \cup E(G) \to \{1, 2, \ldots, p + q\}$ is called a local antimagic total labeling of $G$ if for any two adjacent vertices $u$ and $v$, we have $w_h(u) \neq w_h(v)$, where $w_h(u) = h(u) + \sum h(e)$ over every edge $e$ incident to $u$, is the weight of $u$ under $h$. The local antimagic total chromatic number of $G$, denoted $\chi_{lat}(G)$, is the minimum number of distinct weights of $G$ over all local antimagic total labelings of $G$. A bijection $f : E(G) \to \{1, 2, \ldots, q\}$ is called a local antimagic labeling of $G$ if for any two adjacent vertices $u$ and $v$, we have $f^+(u) \neq f^+(v)$, where $f^+(u) = \sum f(e)$ over every edge $e$ incident to $u$, is the induced vertex label of $u$ under $f$. The local antimagic chromatic number of $G$, denoted $\chi_{la}(G)$, is the minimum number of distinct induced vertex labels of $G$ over all local antimagic labelings of $G$. In this paper, we use a collection of paths with a partial total labeling to construct many infinite families of connected and disconnected graphs with pendant vertices having local antimagic total chromatic number $3$ (and at most $3$ in the bipartite cases). As a by-product, the join of every graph $G$ with $\chi_{lat}(G) = 3$ obtained in our constructions with an isolated vertex $K_1$ has local antimagic chromatic number $4$.

\ms\noindent Keywords: Local antimagic (total) chromatic number, one-point union, cut-and-merge, path \\

\end{abstract}

\section{Introduction}
All graphs considered in this paper are finite, simple, and loopless. For a graph $G=(V,E)$ of order $p$ and size $q$, a bijection $h: V(G)\cup E(G) \to [1,p+q]$ is called a {\it local antimagic total labeling} of $G$ if every pair of adjacent vertices $u$ and $v$ satisfies $w_h(u) \ne w_h(v)$, where the {\it weight} of a vertex $u \in V(G)$ is defined by
\[
w_h(u) = h(u) + \sum_{uv\in E(G)} h(uv).
\]
Viewing the induced weights as vertex colors yields a proper coloring of $G$. Denote by $w_h(G)$ (written $w(h)$ in~\cite{Lau+K+S}) the total number of distinct vertex weights produced by $h$, and call $h$ a local antimagic total $w_h(G)$-coloring. The {\it local antimagic total chromatic number} of $G$ is then
\[
\chi_{lat}(G) = \min\{w_h(G) \mid h \mbox{ is a local antimagic total labeling of } G\},
\]
which naturally satisfies $\chi_{lat}(G) \ge \chi(G)$~\cite{Lau+K+S}.

\ms\nt This parameter extends the edge-labeling analogue introduced in~\cite{Arumugam} (see also~\cite{Bensmail}). Specifically, a bijection $f: E(G) \to [1,q]$ is a {\it local antimagic labeling} of $G$ if $f^+(u) \ne f^+(v)$ for every edge $uv \in E(G)$, where $f^+(u) = \sum_{ux\in E(G)} f(ux)$ is the induced label of $u$. Letting $c_f(G)$ (written $c(f)$ in~\cite{LNS}) count the distinct induced vertex labels under $f$, the {\it local antimagic chromatic number} of $G$ is
\[
\chi_{la}(G) = \min\{c_f(G) \mid f \mbox{ is a local antimagic labeling of } G\}.
\]
We omit the subscripts $h$ and $f$ whenever the labeling is clear from context.

\ms\nt Since evaluating the ordinary chromatic number $\chi(G)$ is NP-hard~\cite{Zukerman}, finding exact values of $\chi_{lat}(G)$ and $\chi_{la}(G)$ is generally intractable. Haslegrave~\cite{Haslegrave} established via probabilistic methods that every connected graph other than $K_2$ admits a local antimagic labeling, so every graph free of $K_2$ components is local antimagic. Building on this result, Lau, Schaffer, and Shiu~\cite{Lau+K+S} proved that every graph is local antimagic total and linked $\chi_{lat}(G)$ to the local antimagic chromatic number of the join $G \vee K_1$, obtained from $G$ by adding a new vertex adjacent to every vertex in $V(G)$.

\begin{theorem}\cite[Theorems 2.1 and 2.3]{Lau+K+S}\label{thm-GVK1}
Let $G$ be a graph of order $p\ge 2$ and size $q$ with $V(G) = \{v_1, v_2, \ldots, v_p\}$.
\begin{enumerate}[(a)]
\item $G$ is local antimagic total, and $\chi(G) \le \chi_{lat}(G) \le \chi_{la}(G\vee K_1) - 1$.
\item If $h$ is a local antimagic total $\chi_{lat}(G)$-coloring such that $\sum_{i=1}^p h(v_i) \ne w_h(v_j)$ for all $1\le j\le p$, then $\chi_{la}(G \vee K_1) = \chi_{lat}(G) + 1$.
\end{enumerate}
\end{theorem}

\ms\nt Throughout this paper, $[a,b] = \{a, a+1, \ldots, b\}$ denotes the set of consecutive integers from $a$ to $b$, and $a^{[n]}$ ($n \ge 2$) denotes $n$ repetitions of $a$. We write $G + H$ for the disjoint union of graphs $G$ and $H$, and $mG$ for $m \ge 2$ disjoint copies of $G$. For $a \ge 1$ and $n \ge 3$, the regular $n$-leg spider $Sp(a^{[n]})$ is formed by merging one end-vertex from each of $n$ copies of $P_{a+1}$ into a single central vertex. Note also that $\chi_{lat}(C_n) = 3$ for every odd $n \ge 3$~\cite[Theorem 3.7]{Lau+K+S}.

\ms\nt In the first part of this series~\cite{Lau-Part1} (extending the amalgamation techniques of~\cite{Lau-JCMCC,Lau+S}), we introduced a cut-and-merge construction on disjoint paths $P_{2n}$ that subdivides selected internal vertices and merges vertex subsets into hubs to generate infinite families of Eulerian graphs with $\chi_{lat}(G) = 3$. Here, we adapt this framework by leaving designated path endpoints unmerged so that they remain as pendant vertices. This approach yields $\chi_{lat}(G) = 3$ for infinite families of connected and disconnected graphs with leaves—including unicyclic graphs with pendant paths, tadpole graphs, generalized hairy cycles $C(k; a, b)$, and regular spiders $Sp((2n-1)^{[k]})$ for $n \ge 2$ and $k \ge 15n - 5$ (with $2 \le \chi_{lat}(Sp((2n-1)^{[k]})) \le 3$ whenever $k \ne 2n - 3$). Applying Theorem~\ref{thm-GVK1}(b), each resulting graph $G$ with $\chi_{lat}(G) = 3$ also satisfies $\chi_{la}(G \vee K_1) = 4$.

\begin{figure}[H]
\centerline{\epsfig{file=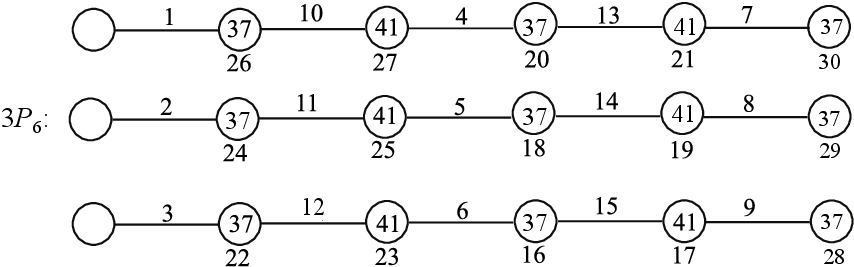, width=8cm}}
\caption{Graph $3P_6$ with the initial labeling $g$.}\label{fig:3P6_g}
\end{figure}

\ms\nt Our constructions rely on a partial total labeling of $kP_{2n}$ ($k, n \ge 2$). Label the vertices and edges of the $i$-th copy of $P_{2n}$ ($1 \le i \le k$) as $\{v_{i,j} \mid 0 \le j \le 2n-1\}$ and $\{e_{i,j} = v_{i,j-1}v_{i,j} \mid 1 \le j \le 2n-1\}$, respectively, so that $kP_{2n}$ has order $2nk$ and size $(2n-1)k$. Define a partial labeling
\[
g : \bigl(V(kP_{2n}) \cup E(kP_{2n})\bigr) \setminus \{v_{i,0} \mid 1 \le i \le k\} \to [1, (4n-2)k]
\]
by setting, for each $1 \le i \le k$:
\begin{enumerate}[(a)]
\item $g(e_{i,2r-1}) = (r-1)k + i$ for $1 \le r \le n$ (using edge labels $[1, nk]$);
\item $g(e_{i,2r}) = (n+r-1)k + i$ for $1 \le r \le n-1$ (using edge labels $[nk+1, (2n-1)k]$);
\item $g(v_{i,2r-1}) = (4n-2r-1)k + 1 - 2i$ for $1 \le r \le n-1$ (using odd vertex labels in $[(2n-1)k+1, (4n-3)k-1]$);
\item $g(v_{i,2r}) = (4n-2r-1)k + 2 - 2i$ for $1 \le r \le n-1$ (using even vertex labels in $[(2n-1)k+2, (4n-3)k]$);
\item $g(v_{i,2n-1}) = (4n-2)k + 1 - i$ (using vertex labels $[(4n-3)k+1, (4n-2)k]$).
\end{enumerate}
Observe that $g$ uses each integer in $[1, (4n-2)k]$ exactly once, leaving only the left endpoints $\{v_{i,0} \mid 1 \le i \le k\}$ unlabeled. A direct check for $1 \le i \le k$ and $1 \le r \le n-1$ gives:
\begin{align*}
w_g(v_{i,2r-1}) &= [(r-1)k+i] + [(4n-2r-1)k+1-2i] + [(n+r-1)k+i] = (5n-3)k + 1 = W_1,\\
w_g(v_{i,2n-1}) &= [(n-1)k+i] + [(4n-2)k+1-i] = (5n-3)k + 1 = W_1,\\
w_g(v_{i,2r}) &= [(n+r-1)k+i] + [(4n-2r-1)k+2-2i] + [rk+i] = (5n-2)k + 2 = W_2.
\end{align*}
Hence, all labeled vertices alternate between the two distinct weights $W_1$ and $W_2 = W_1 + k + 1$. We refer to $g$ as the {\it initial labeling} of $kP_{2n}$. Figure~\ref{fig:3P6_g} illustrates $g$ on $3P_6$, where circled numbers indicate induced vertex weights and uncircled numbers indicate assigned labels.

\ms\nt Finally, we recall a pairing property for two arithmetic progressions of odd length $k = 2t + 1 \ge 3$ and common difference $d \ge 1$, namely $A_k = \{a + (i-1)d \mid 1 \le i \le k\}$ and $B_k = \{b + (i-1)d \mid 1 \le i \le k\}$.

\begin{lemma}\label{lem-AS}
For $k = 2t + 1 \ge 3$, the elements of $A_k$ and $B_k$ can be matched into $k$ disjoint pairs $(x_i, y_i) \in A_k \times B_k$ whose sums $x_i + y_i$ form the arithmetic progression $\{a + b + td + (i-1)d \mid 1 \le i \le k\}$.
\end{lemma}

\begin{proof}
Pair the elements column by column using the $2 \times k$ array below:
\[
\fontsize{9}{12}\selectfont
\begin{tabu}{|c|c|c|c|c|c|c|c|c|c|c|}\hline
a & a+(t+1)d & a+d & a+(t+2)d & \cdots & a+(2t-1)d & a+(t-1)d & a+(2t)d & a+td \\\hline
b+td & b & b+(t+1)d & b+d & \cdots & b+(t-2)d & b+(2t-1)d & b+(t-1)d & b+(2t)d \\\hline
\end{tabu}
\]
In the first row, odd-indexed columns list $a, a+d, \ldots, a+td$ while even-indexed columns list $a+(t+1)d, \ldots, a+(2t)d$. In the second row, odd-indexed columns list $b+td, b+(t+1)d, \ldots, b+(2t)d$ while even-indexed columns list $b, b+d, \ldots, b+(t-1)d$. Summing each column gives $a + b + td + (i-1)d$ for the $i$-th column ($1 \le i \le k$).
\end{proof}

\section{Graphs with pendant vertices}

We shall need the following result in~\cite[Theorem 1]{AGK} to prove our next theorem.

\begin{theorem}\label{thm-AGK-=sumpart}
Let $k, s$, and $m$ be positive integers. The set $\{1, 2, \ldots, k\}$ of integers contains $m$ disjoint subsets $A_1, A_2, \ldots, A_m$ such that the sum of all elements of each $A_\alpha$ is equal to $s$ if and only if
\[
2m - 1 \le s \le \frac{k(k+1)}{2m}.
\]
\end{theorem}

\begin{theorem}\label{thm-G_m(k,n)}
Let $k \ge 3$, $n \ge 2$, and $m \ge 1$ be integers such that $2m \mid k(k+1)$, $k \ge 2m - 1$, and $k \ne 2m$. There exists a non-empty family $\mathcal{G}_m(k, n)$ of graphs of order $(2n - 1)k$ and size $(2n - 1)k$, each having $c$ components ($1 \le c \le m$), such that $2 \le \chi_{lat}(G) \le 3$ for every $G \in \mathcal{G}_m(k, n)$. Moreover, $\chi_{lat}(G) = 3$ whenever $G$ is non-bipartite. 
\end{theorem}

\begin{proof}
Consider $kP_{2n}$ ($k \ge 3$, $n \ge 2$) with the initial labeling $g$. Note that the initial edges incident to $\{v_{i,0} \mid 1 \le i \le k\}$ carry the labels $\{g(e_{i,1}) = i \mid 1 \le i \le k\} = [1, k]$, whose total sum is $\frac{k(k+1)}{2}$. Since $2m \mid k(k+1)$, letting $s = \frac{k(k+1)}{2m}$ in Theorem~\ref{thm-AGK-=sumpart} gives $2m(2m-1) \le k(k+1)$, which is equivalent to $k \ge 2m - 1$. Thus, under the given hypothesis, the set $[1, k]$ can be partitioned into $m$ non-empty subsets $A_1, A_2, \dots, A_m$ (of possibly different sizes $s_\alpha = |A_\alpha| \ge 1$ with $\sum_{\alpha=1}^m s_\alpha = k$) such that the sum of elements in each $A_\alpha$ is the constant $\frac{k(k+1)}{2m}$. Note that at most one $s_\alpha$ equals $1$, and equality implies $m \ge 2$. 

\ms\nt For each $1 \le \alpha \le m$, let $B_\alpha = \{v_{i,0} \mid i \in A_\alpha\}$, and merge all $s_\alpha$ vertices in $B_\alpha$ into a single unlabeled vertex $v_\alpha$ of degree $s_\alpha$. This yields $m$ disjoint trees (specifically, $P_{2n}$ if $s_\alpha = 1$, $P_{4n-1}$ if $s_\alpha = 2$, or the spider graph $Sp((2n-1)^{[s_\alpha]})$ if $s_\alpha \ge 3$) with core vertices $v_1, \dots, v_m$, where the incident edge labels at each $v_\alpha$ sum to $\frac{k(k+1)}{2m}$.

\ms\nt Next, choose any $m$-element subset $M \subseteq \{v_{i, 2r-1} \mid 1 \le i \le k,\, 2 \le r \le n\}$, and bijectively merge each vertex $v_\alpha$ ($1 \le \alpha \le m$) with a vertex in $M$, retaining the vertex label from $M$. Since every vertex in $M$ is at distance $2r - 1 \ge 3$ from $v_{i,0}$, no loops or multiple edges are created, so the resulting graph $G$ is simple. Moreover, $G$ has order $2nk - (k - m) - m = (2n - 1)k$, size $(2n - 1)k$, and $c$ components ($1 \le c \le m$). Let $\mathcal{G}_m(k, n)$ be the family of all non-isomorphic graphs obtained in this manner.

\ms\nt Under the induced bijective total labeling $g : V(G) \cup E(G) \to [1, (4n - 2)k]$, every unmerged vertex retains its weight $W_1 = (5n - 3)k + 1$ or $W_2 = W_1 + k + 1$, whereas each merged vertex $v_\alpha$ ($1 \le \alpha \le m$) has weight
\[
w_g(v_\alpha) = W_1 + \frac{k(k+1)}{2m} = W_3.
\]
Since $k \ge 3$, $m \ge 1$, and $k \ne 2m$, we have $\frac{k(k+1)}{2m} > 0$ and $\frac{k(k+1)}{2m} \ne k + 1$, so $W_1, W_2, W_3$ are mutually distinct. Furthermore, because every vertex in $M$ originally had weight $W_1$, was adjacent only to vertices of weight $W_2$, and was non-adjacent to every $v_{i,0}$, no two vertices in $\{v_1, \dots, v_m\}$ are adjacent in $G$. Thus, $g$ induces a local antimagic total $3$-coloring of $G$, giving $2 \le \chi(G) \le \chi_{lat}(G) \le 3$. Whenever $G$ is non-bipartite (for instance, if some $v_\alpha$ is merged with a vertex $v_{i, 2r-1} \in M$ for which $i \in A_\alpha$, i.e. $v_{i,0} \in B_\a$, forming an odd cycle $C_{2r-1}$), we have $3 \le \chi(G) \le \chi_{lat}(G) \le 3$. Otherwise, $G$ is bipartite and $2 \le \chi_{lat}(G) \le 3$. The theorem holds.
\end{proof}

%\nt Recall that $\chi_{lat}(P_n) = 2$ except $\chi_{lat}(P_4)=3$. If we merge every $v_There are infinitely many trees $T$ having $k\ge 3$ pendant vertices and size $ka$ for odd $a\ge 3$ with $2\le \chi_{lat}(T) = 3$. \end{corollary}

\nt A tadpole graph $T(a, b)$ is the one-point union of a cycle $C_a$, $a \ge 3$, with an end-vertex of a path $P_{b+1}$, $b \ge 1$, so that $T(a, b)$ has order and size $a + b$. 

\begin{corollary}\label{cor-tadpole}
There exist infinitely many tripartite graphs $G$ such that every component of $G$ is the one-point union of an odd cycle with an end-vertex of at least $1$ path. In particular, we can have:
\begin{enumerate}[(i)]
\item $G$ is the disjoint union of an odd cycle and $t \ge 1$ copies of isomorphic tadpole graphs formed by odd cycles and paths all of equal size; or else, $G$ is the disjoint union of $t+1$ tadpole graphs with at most $t$ of them isomorphic.
\item $G$ is the tadpole graph $T(2n-1, 4n-2)$ for $n \ge 3$.
\end{enumerate}
\end{corollary}

\begin{proof}
In constructing a graph in $\mathcal{G}_m(k,n)$, if every $v_\alpha$ is merged with a vertex $v_{i,2r-1} \in M$ ($r \in [2,n]$) for which $i \in A_\alpha$, then that component is the one-point union of an odd cycle $C_{2r-1}$ with an end-vertex of $s_\alpha - 1$ copies of $P_{2n}$ (which do not exist if $s_\alpha = 1$) and a path $P_{2n-2r}$ (which does not exist if $r = n$). In particular:
\begin{enumerate}[(i)]
\item let $k = 2t + 1 \ge 3$, $m = t + 1$, and $r = n$ such that $A_\a = \{\a, 2t+1-\a \mid 1\le \a\le t\}$ and $A_{t+1} = \{2t+1\}$. Thus, the $t$ paths $P_{4n-1}$ yield $t$ copies of the tadpole graph $T(2n-1, 2n)$, while the remaining $P_{2n}$ yields the cycle $C_{2n-1}$; or else, if $v_{t+1}$ is merged with a vertex $v_{t+1, 2r-1}$, $r\in [2,n-1]$, then the $P_{2n}$ yields the tadpole graph $T(2r-1,2n-2r)$.
\item let $k = 3$, $m = 2$, and $r = n$, with $v_1$ merged to $v_{1,2n-1}$ and $v_2$ merged to $v_{3,2n-1}$.
\end{enumerate}
\end{proof}

\begin{example}
Up to isomorphism, when $m = 1$ ($k \ge 3$), $\mathcal{G}_1(k,n)$ has exactly $n - 1$ graphs. Now consider $k = n = 3$ so that $r \in \{2, 3\}$ and $m \in \{1, 2\}$. For $m = 2$, we must have $B_1 = \{v_{1,0}, v_{2,0}\}$ and $B_2 = \{v_{3,0}\}$. By symmetry, we may assume $v_1$ is merged with a vertex $v \in \{v_{i,3}, v_{i,5} \mid i = 1, 3\}$ and $v_2$ is merged with a vertex $v' \in \{v_{i,3}, v_{i,5} \mid i = 1, 2, 3\}$ such that $v \ne v'$. Moreover, if $v_1$ is merged with $v_{3,3}$ (respectively, $v_{3,5}$), then $v_2$ must merge with $v_{1,3}$, $v_{1,5}$, or $v_{3,5}$ (respectively, $v_{1,3}$, $v_{1,5}$, or $v_{3,3}$). Therefore, $\mathcal{G}_2(3,3)$ contains exactly $2(5) + 2(3) = 16$ non-isomorphic graphs. Three of these graphs are shown in Figure~\ref{fig:G2(33)1}.
\begin{figure}[H]
\centerline{\epsfig{file=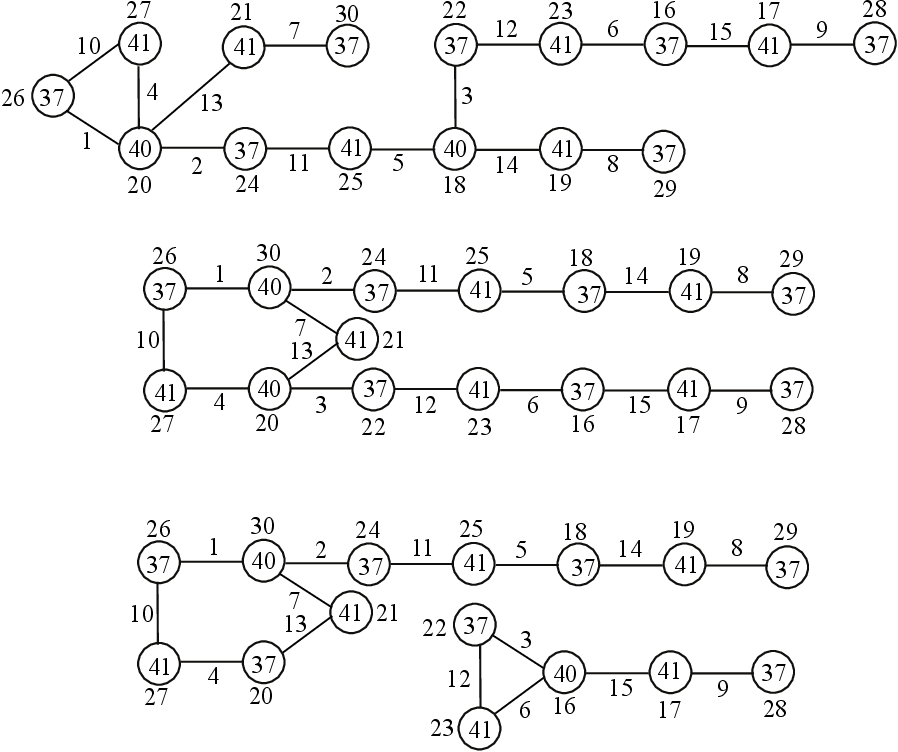, width=8cm}}
\caption{Two connected graphs and one disconnected graph in $\mathcal{G}_2(3,3)$.}\label{fig:G2(33)1}
\end{figure}
\rsq
\end{example}

\begin{corollary}\label{cor-cyclic-hairy}
Let $k \ge 3$, $n \ge 3$, and $m \ge 3$ be integers such that $2m \mid k(k+1)$, $k \ge 2m - 1$, and $k \ne 2m$, and let $(A_1, A_2, \dots, A_m)$ be any ordered partition of $[1, k]$ into $m$ subsets of constant sum $\frac{k(k+1)}{2m}$ with $s_\alpha = |A_\alpha| \ge 1$ (where different cyclic orderings of the subsets may yield non-isomorphic graphs). For any choice of integers $r_1, r_2, \dots, r_m \in [2, n - 1]$, there exists a $1$-connected unicyclic graph $G \in \mathcal{G}_m(k, n)$ obtained from a cycle with $m$ designated vertices $x_1, x_2, \dots, x_m$ in cyclic order such that:
\begin{enumerate}[(i)]
\item the distance along the cycle between $x_\alpha$ and $x_{\alpha+1}$ (indices modulo $m$) is the odd integer $2r_{\alpha+1} - 1 \ge 3$;
\item each vertex $x_\alpha$ ($1 \le \alpha \le m$) is identified with an end-vertex of $s_\alpha$ disjoint paths of positive even lengths—namely, $s_\alpha - 1$ paths of length $2n - 1$ and one path of length $2n - 2r_{\alpha+1}$; and
\item $2 \le \chi_{lat}(G) \le 3$, with $\chi_{lat}(G) = 3$ whenever $m$ is odd.
\end{enumerate}
Moreover, if $r_{\alpha+1} = n$ for some $\alpha$, the path of length $2n - 2r_{\alpha+1}$ degenerates to a single vertex, leaving $s_\alpha - 1$ pendant paths of length $2n - 1$ attached at $x_\alpha$.
\end{corollary}

\begin{proof}
Fix any ordered partition $(A_1, A_2, \dots, A_m)$ of $[1, k]$ into $m$ subsets of constant sum $\frac{k(k+1)}{2m}$. Following the construction in Theorem~\ref{thm-G_m(k,n)}, let $B_\alpha = \{v_{i,0} \mid i \in A_\alpha\}$ be merged into $v_\alpha$ for $1 \le \alpha \le m$. Choose one representative index $i_\alpha \in A_\alpha$ for each $1 \le \alpha \le m$, set $M = \{v_{i_\alpha, 2r_\alpha - 1} \mid 1 \le \alpha \le m\}$, and merge each $v_\alpha$ with $v_{i_{\alpha+1}, 2r_{\alpha+1}-1}$ (indices modulo $m$, so $v_\alpha$ is merged into a path originating from $B_{\alpha+1}$) to form the vertex $x_\alpha$. Since the indexing $(A_1, \dots, A_m)$ is arbitrary, permuting the order of the subsets changes the cyclic sequence $(s_1, s_2, \dots, s_m)$ of pendant path counts around the cycle and can therefore produce non-isomorphic graphs.

\ms\nt For each $\alpha$, the subpath $v_{i_\alpha, 0}v_{i_\alpha, 1}\cdots v_{i_\alpha, 2r_\alpha - 1}$ joins $x_\alpha$ to $x_{\alpha-1}$ via $2r_\alpha - 1$ edges, so $x_1, x_2, \dots, x_m$ lie in cyclic order around a cycle of length $\sum_{\alpha=1}^m (2r_\alpha - 1)$ with consecutive distance $2r_{\alpha+1} - 1 \ge 3$. At each $x_\alpha$, the remaining $s_\alpha - 1$ paths $P_{2n}$ incident to $v_\alpha$ have even length $2n - 1$, while the tail $v_{i_{\alpha+1}, 2r_{\alpha+1}-1}\cdots v_{i_{\alpha+1}, 2n-1}$ has even length $2n - 2r_{\alpha+1} \ge 2$ (or $0$ if $r_{\alpha+1} = n$). Finally, when $m$ is odd, the cycle length $\sum_{\alpha=1}^m (2r_\alpha - 1)$ is a sum of $m$ odd integers and is therefore odd, so $G$ is tripartite and $\chi_{lat}(G) = 3$ by Theorem~\ref{thm-G_m(k,n)}.
\end{proof}

\begin{example}
We illustrate how permuting the subset order in Corollary~\ref{cor-cyclic-hairy} produces non-isomorphic graphs even when all cycle intervals $2r_\alpha - 1$ are equal:
\begin{enumerate}[(a)]
\item Let $k = 14$, $n = 3$, and $m = 5$, so that $\frac{k(k+1)}{2m} = 21$. Partition $[1, 14]$ into the five subsets
\begin{gather*}
A_1 = \{7, 14\}, \quad A_2 = \{8, 13\}, \quad A_3 = \{3, 6, 12\}, \\
A_4 = \{1, 9, 11\}, \quad A_5 = \{2, 4, 5, 10\},
\end{gather*}
each summing to $21$, with sizes $2, 2, 3, 3$, and $4$, respectively (defining $B_\alpha = \{v_{i,0} \mid i \in A_\alpha\}$ for $1 \le \alpha \le 5$). Setting $r_1 = r_2 = r_3 = r_4 = r_5 = 2$ (so consecutive attachment vertices on the cycle $C_{15}$ are at distance $3$):
\begin{itemize}
\item Using the ordered partition $(A_1, A_2, A_3, A_4, A_5)$ yields a tripartite graph $H_1 \in \mathcal{G}_5(14, 3)$ whose five attachment vertices around $C_{15}$ have degrees $(4, 4, 5, 5, 6)$ in cyclic order.
\item Reordering the subsets as $(A_1, A_2=\{3,6,12\}, A_3=\{8,13\}, A_4, A_5)$ yields a non-isomorphic tripartite graph $H_2 \in \mathcal{G}_5(14, 3)$ whose five attachment vertices around $C_{15}$ have degrees $(4, 5, 4, 5, 6)$ in cyclic order.
\end{itemize}
Both $H_1$ and $H_2$ are $1$-connected unicyclic tripartite graphs of order and size $70$ satisfying $\chi_{lat}(H_i) = 3$ ($i = 1, 2$). The graph $H_1$ with a local antimagic total 3-coloring is shown in Figure~\ref{fig:HC22334}.
\begin{figure}[H]
\centerline{\epsfig{file=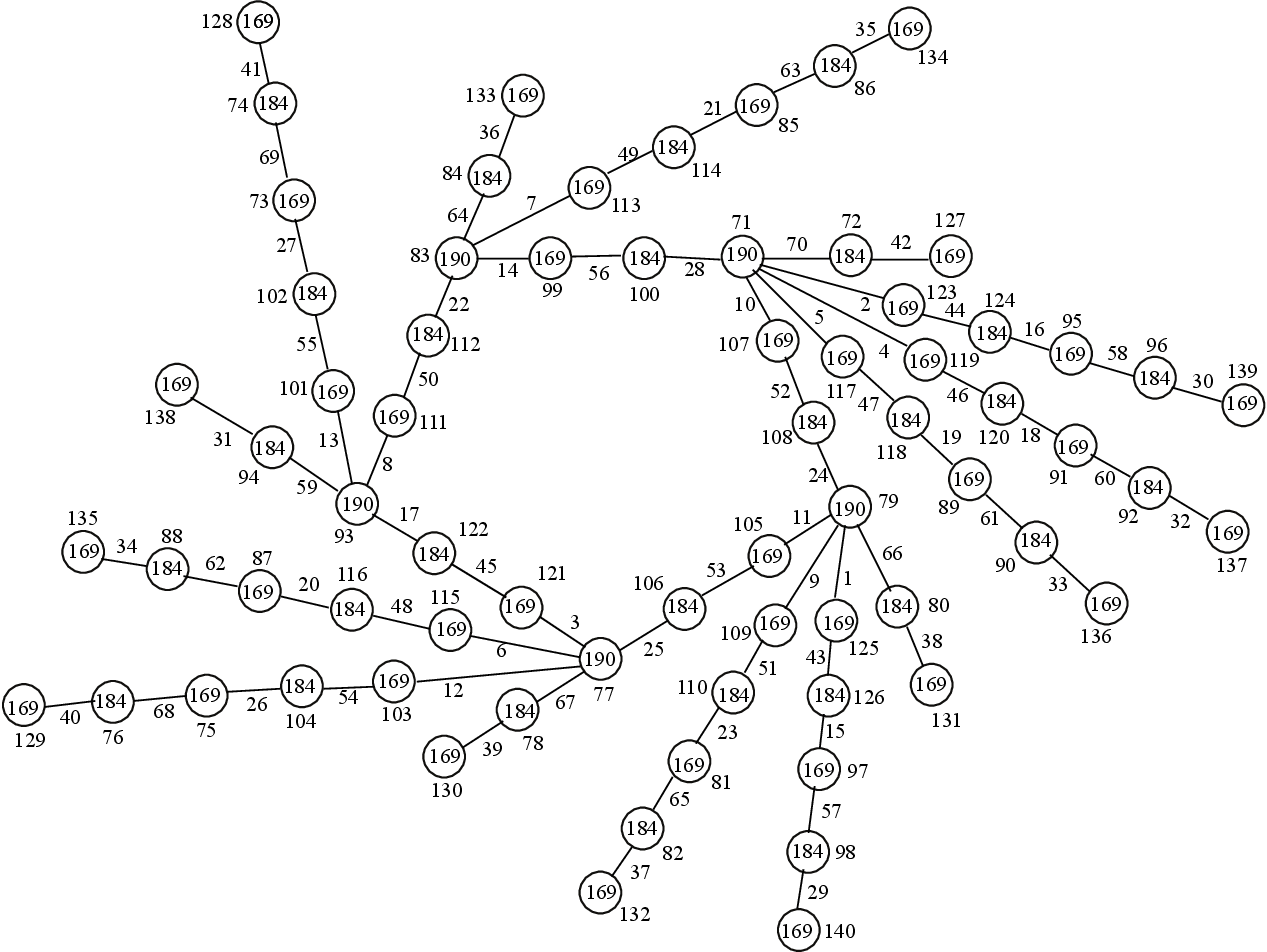, width=12cm}}
\caption{A unicyclic graph in $\mathcal{G}_5(14,3)$.}\label{fig:HC22334}
\end{figure}

\item Let $k = 16$, $n = 3$, and $m = 4$, so that $\frac{k(k+1)}{2m} = 34$. Partition $[1, 16]$ into the four subsets
\[
A_1 = \{3, 15, 16\}, \quad A_2 = \{7, 13, 14\}, \quad A_3 = \{1, 10, 11, 12\}, \quad A_4 = \{2, 4, 5, 6, 8, 9\},
\]
each summing to $34$, with sizes $3, 3, 4$, and $6$, respectively (defining $B_\alpha = \{v_{i,0} \mid i \in A_\alpha\}$ for $1 \le \alpha \le 4$ as in Theorem~\ref{thm-G_m(k,n)}). Setting $r_1 = r_2 = r_3 = r_4 = 2$ (so consecutive attachment vertices on the cycle $C_{12}$ are at distance $3$):
\begin{itemize}
\item Using the ordered partition $(A_1, A_2, A_3, A_4)$ yields a graph $G_1 \in \mathcal{G}_4(16, 3)$ whose four attachment vertices around $C_{12}$ have degrees $(5, 5, 6, 8)$ in cyclic order.
\item Reordering the subsets as $(A_1, A_2=\{1,10,11,12\}, A_3=\{7,13,14\}, A_4)$ yields a non-isomorphic graph $G_2 \in \mathcal{G}_4(16, 3)$ whose four attachment vertices around $C_{12}$ have degrees $(5, 6, 5, 8)$ in cyclic order.
\end{itemize}
Both $G_1$ and $G_2$ are $1$-connected unicyclic bipartite graphs of order and size $80$ satisfying $2 \le \chi_{lat}(G_i) \le 3$ ($i = 1, 2$).
\end{enumerate}\rsq
\end{example}

\nt Let $C(k; a, b)$ be the graph obtained from a cycle $C_{ka}$ with vertices $u_1, u_2, \dots, u_{ka}$ and $k$ copies of $P_{b+1}$ by identifying an end-vertex of the $i$-th $P_{b+1}$ with vertex $u_{(i-1)a+1}$ for $1 \le i \le k$. Note that $C(k; a, b)$ is a $1$-connected unicyclic graph of order and size $k(a + b)$ having $k$ pendant vertices. The next theorem determines $\chi_{lat}(C(k; a, b))$ whenever $k \ge 3$ and $a \ge 3$ are odd and $b \ge 2$ is even.

\begin{theorem}\label{thm-C(k;a,b)}
For any odd integers $k, a \ge 3$ and any even integer $b \ge 2$, $\chi_{lat}(C(k; a, b)) = 3$. Equivalently, $\chi_{lat}(C(k; 2r - 1, 2n - 2r)) = 3$ for all odd $k \ge 3$, $n \ge 3$, and $r \in [2, n - 1]$.
\end{theorem}

\begin{proof}
Write $a = 2r - 1$ and $b = 2n - 2r$, where $r = \frac{a+1}{2} \ge 2$ and $n = r + \frac{b}{2} \ge 3$ (so $r \in [2, n - 1]$). Consider $kP_{2n}$ with odd $k = 2t + 1 \ge 3$ and $n \ge 3$, equipped with the initial labeling $g$. Throughout the proof, we use $k$ or $2t + 1$ interchangeably as convenient. For each $i \in [1, k]$, subdivide $v_{i,2r-1}$ (with $g(v_{i,2r-1}) = (4n - 2r - 1)k + 1 - 2i$) into two vertices, denoted $v'_{i,2r-1}$ and $v''_{i,2r-1}$, to obtain two paths $P^i_{2r} = v_{i,0}v_{i,1}\cdots v'_{i,2r-1}$ and $P^i_{2n-2r+1} = v''_{i,2r-1}v_{i,2r}\cdots v_{i,2n-1}$. Retain the $k$ labels of $v_{i,2r-1}$, which form an arithmetic progression with common difference $d = -2$, namely $A_k = \{(4n - 2r - 1)k + 1 - 2i\}_{i=1}^k$. 

\ms\nt Now, the end-edge labels of $P^i_{2r}$ form two arithmetic progressions $S'_k = \{i\}_{i=1}^k$ and $S''_k = \{(r - 1)k + i\}_{i=1}^k$ with common difference $d = 1$. By Lemma~\ref{lem-AS}, we can partition the elements of $S'_k$ and $S''_k$ into $k$ disjoint pairs from distinct sequences whose pair sums form an arithmetic progression with common difference $d = 1$, namely
\[
\left\{1 + \bigl((r - 1)k + 1\bigr) + t + (i - 1) = (r - 1)k + 1 + \frac{k - 1}{2} + i = \frac{(2r - 1)k + 1}{2} + i\right\}_{i=1}^k.
\]
Accordingly, we merge the pairs $\{v_{1,0}, v'_{t+1, 2r-1}\}$, $\{v_{t+2, 0}, v'_{1, 2r-1}\}$, $\{v_{2,0}, v'_{t+2,2r-1}\}$, $\{v_{t+3, 0}, v'_{2, 2r-1}\}$, $\{v_{3,0}, v'_{t+3, 2r-1}\}$, $\ldots$, $\{v_{2t,0}, v'_{t-1, 2r-1}\}$, $\{v_{t,0}, v'_{2t,2r-1}\}$, $\{v_{2t+1,0}, v'_{t,2r-1}\}$, and $\{v_{t+1,0}, v'_{2t+1, 2r-1}\}$ into $2t + 1$ unlabeled vertices denoted by $v_1, v_{t+2}, v_2, v_{t+3}, v_3, \ldots, v_{2t}, v_t, v_{2t+1}, v_{t+1}$, respectively. This produces a cycle of odd order and size $k(2r - 1)$ with $k$ unlabeled vertices whose incident edge-label sums form an arithmetic progression with common difference $d = 1$. The cyclic order of these unlabeled vertices around the cycle is $v_1, v_{t+2}, v_2, v_{t+3}, \dots, v_t, v_{2t+1}, v_{t+1}$, where consecutive vertices in this order are at distance $2r - 1$ and the $i$-th vertex in the sequence has incident edge-label sum $\frac{(2r - 1)k + 1}{2} + i$ in the cycle.

\ms\nt Since the vertices $v''_{i, 2r-1}$ ($1 \le i \le k$) are also incident to edge labels forming an arithmetic progression with common difference $d = 1$, namely $\{nk + (r - 1)k + i\}_{i=1}^k$, we bijectively merge $v''_{i,2r-1}$ with the $i$-th vertex in the sequence $v_1, v_{t+2}, v_2, v_{t+3}, \dots, v_t, v_{2t+1}, v_{t+1}$ to obtain $2t + 1$ unlabeled vertices $x_1, x_2, \ldots, x_{2t+1}$ of degree $3$, whose incident edge-label sums form a new arithmetic progression with first term $\frac{1}{2}[(2r - 1)k + 3] + [nk + (r - 1)k + 1] = \frac{1}{2}[(2n + 4r - 3)k + 5]$ and common difference $d = 2$. Finally, labeling $x_1, x_2, \ldots, x_{2t+1}$ sequentially with the elements of $A_k$ yields
\[
w_g(x_i) = \frac{1}{2}\bigl[(2n + 4r - 3)k + 5\bigr] + (4n - 2r - 1)k - 1 = \frac{1}{2}\bigl[(10n - 5)k + 3\bigr] = W_3.
\]
The resulting graph consists of a cycle $C_{k(2r-1)}$ with vertices $x_1, x_2, \dots, x_{2t+1}$, each at distance $2n - 2r$ from a pendant vertex in $\{v_{i,2n-1} \mid 1 \le i \le k\}$, which is isomorphic to $C(k; 2r - 1, 2n - 2r)$. Thus, $C(k; 2r - 1, 2n - 2r)$ is a $1$-connected tripartite graph with $k$ pendant vertices that admits a local antimagic total $3$-coloring under $g$ with weights $W_1 = (5n - 3)k + 1$, $W_2 = (5n - 2)k + 2$, and $W_3$. Hence, $3 = \chi(C(k; 2r - 1, 2n - 2r)) \le \chi_{lat}(C(k; 2r - 1, 2n - 2r)) \le 3$, and the theorem holds.
\end{proof}

\begin{example}
For $k = n = 3$, we have $r = 2$ and obtain $C(3; 3, 2)$ as shown in Figure~\ref{fig:C(3;3,2)}. 
\begin{figure}[H]
\centerline{\epsfig{file=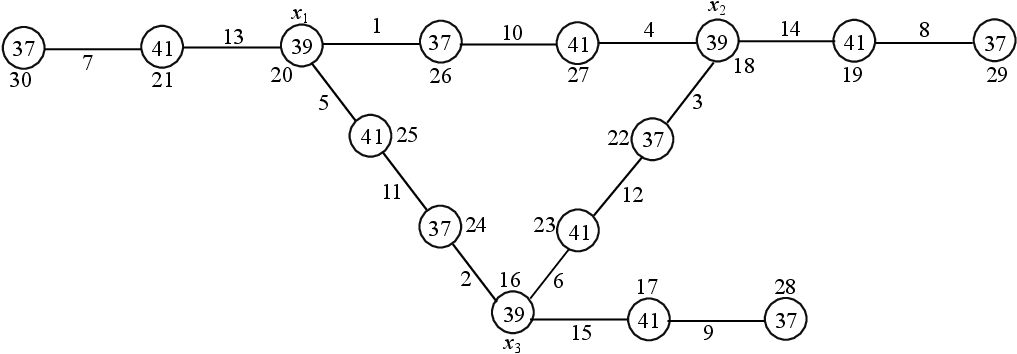, width=10cm}}
\caption{Graph $C(3;3,2)$.}\label{fig:C(3;3,2)}
\end{figure}
\rsq
\end{example}

\begin{remark}
Note that Corollary~\ref{cor-cyclic-hairy} and Theorem~\ref{thm-C(k;a,b)} yield disjoint families of unicyclic graphs with pendant paths. In Theorem~\ref{thm-C(k;a,b)}, every attachment vertex $x_\alpha$ on the cycle has degree~$3$ (carrying a single pendant path). By contrast, in Corollary~\ref{cor-cyclic-hairy}, having $s_\alpha = 1$ for all $1 \le \alpha \le m$ (when $r_{\alpha+1} \le n - 1$) would force $m = k$, violating $k \ge 2m - 1$, whereas having $s_\alpha = 2$ for all $1 \le \alpha \le m$ (when $r_{\alpha+1} = n$) would force $k = 2m$, which is excluded in Theorem~\ref{thm-G_m(k,n)} to avoid $W_3 = W_2$. Thus, Corollary~\ref{cor-cyclic-hairy} provides a multi-path, non-uniform generalization of $C(k; a, b)$ in which consecutive cycle distances $2r_\alpha - 1$ need not be equal and at least one attachment vertex carries multiple pendant paths.
\end{remark}

\nt It is trivial that $\chi_{lat}(Sp(1^{[m]})) = 2$. In~\cite[Theorems 2.1 and 2.2]{Lau-JCMCC}, the author completely determined the local antimagic total chromatic number of spider graphs $Sp(2^{[n]})$ for $n \ge 3$ and $Sp(1^{[m]}, 2^{[n]})$ for $m, n \ge 1$ with $m + n \ge 3$, and posed the following problem~\cite[Problem 3.1]{Lau-JCMCC}.

\begin{problem}
Characterize spider graphs with local antimagic total chromatic number $2$.
\end{problem}

\nt We now give a sufficient condition for $\chi_{lat}(Sp((2n-1)^{[k]})) = 3$.

\begin{theorem}\label{thm-spider}
For integers $n \ge 2$ and $k \ge 15n - 5$, $\chi_{lat}(Sp((2n - 1)^{[k]})) = 3$. Otherwise, for $k \ne 2n - 3$, $2 \le \chi_{lat}(Sp((2n - 1)^{[k]})) \le 3$.
\end{theorem}

\begin{proof}
Let $G = Sp((2n - 1)^{[k]})$, where $n \ge 2$ and $k \ge 3$. Consider $kP_{2n}$ with the initial labeling $g$ as defined in Section~1. Merge all the unlabeled vertices $v_{i,0}$ ($1 \le i \le k$) into a single vertex $u$ to obtain $G$, and set $g(u) = (4n - 2)k + 1$. Thus, $G$ admits a local antimagic total $3$-coloring with $w_g(u) = (4n - 2)k + 1 + \frac{k(k + 1)}{2} = W_3$, while all other vertices alternate between weights $W_1 = (5n - 3)k + 1$ and $W_2 = (5n - 2)k + 2$. Now, $W_1 = W_3$ implies $(n - 1)k = \frac{k(k + 1)}{2}$, so $k = 2n - 3$. Moreover, $W_2 = W_3$ implies $nk + 1 = \frac{k(k + 1)}{2}$, so $n = \frac{k + 1}{2} - \frac{1}{k}$, which is not an integer. Thus, for $n \ge 2$ and $k \ne 2n - 3$, $W_1$, $W_2$, and $W_3$ are mutually distinct, giving $2 = \chi(G) \le \chi_{lat}(G) \le 3$.

\ms\nt Now suppose $k \ge 15n - 5$ and, to the contrary, that $\chi_{lat}(G) = 2$. Let $f : V(G) \cup E(G) \to [1, N]$, where $N = (4n - 2)k + 1$, be a local antimagic total $2$-coloring of $G$. Let $(V_1, V_2)$ be the bipartition of $V(G)$, where $V_1 = \{v_{i,2r-1} \mid 1 \le i \le k,\, 1 \le r \le n\}$ with $|V_1| = nk$, and $V_2 = \{u, v_{i,2r} \mid 1 \le i \le k,\, 1 \le r \le n - 1\}$ with $|V_2| = (n - 1)k + 1$, such that $w(v_{i,2r-1}) = X_1$ and $w(u) = w(v_{i,2r}) = X_2$. Since every edge in $E(G)$ has one endpoint in $V_1$ and one endpoint in $V_2$, summing the vertex weights over $V_2$ gives
\[
\bigl((n - 1)k + 1\bigr)X_2 = \sum_{v \in V_2} f(v) + \sum_{e \in E(G)} f(e) = \frac{N(N + 1)}{2} - S_1,
\]
where $S_1 = \sum_{v \in V_1} f(v)$ and $\frac{N(N + 1)}{2} = \bigl((4n - 2)k + 1\bigr)\bigl((2n - 1)k + 1\bigr)$. Solving for $S_1$ yields
\begin{equation}\label{eq-S1}
S_1 = \bigl((4n - 2)k + 1\bigr)\bigl((2n - 1)k + 1\bigr) - \bigl((n - 1)k + 1\bigr)X_2.
\end{equation}

\nt Let $E_u \subset E(G)$ be the set of $k$ edges incident to the core vertex $u$. Since $V_1$, $\{u\}$, and $E_u$ are pairwise disjoint subsets of $V(G) \cup E(G)$ containing $nk + 1 + k = (n + 1)k + 1$ elements in total, we have
\[
S_1 + X_2 = \sum_{v \in V_1} f(v) + f(u) + \sum_{e \in E_u} f(e) \ge \sum_{i=1}^{(n+1)k+1} i = \frac{\bigl((n + 1)k + 1\bigr)\bigl((n + 1)k + 2\bigr)}{2}.
\]
Substituting $S_1$ from~\eqref{eq-S1} into this inequality yields
\[
(n - 1)kX_2 \le \bigl((4n - 2)k + 1\bigr)\bigl((2n - 1)k + 1\bigr) - \frac{\bigl((n + 1)k + 1\bigr)\bigl((n + 1)k + 2\bigr)}{2}.
\]
Moreover, since $X_2 = f(u) + \sum_{e \in E_u} f(e) \ge \sum_{i=1}^{k+1} i = \frac{(k + 1)(k + 2)}{2}$ and $(n - 1)k > 0$, we obtain
\[
\frac{(n - 1)k(k + 1)(k + 2)}{2} \le \bigl((4n - 2)k + 1\bigr)\bigl((2n - 1)k + 1\bigr) - \frac{\bigl((n + 1)k + 1\bigr)\bigl((n + 1)k + 2\bigr)}{2}.
\]
Multiplying both sides by $2$ and expanding gives
\[
(n - 1)k^3 + (3n - 3)k^2 + (2n - 2)k \le (15n^2 - 18n + 3)k^2 + (9n - 9)k.
\]
Dividing through by $(n - 1)k > 0$ simplifies this to
\[
k^2 - (15n - 6)k - 7 \le 0.
\]
Since $(15n - 6)^2 + 28 < (15n - 5)^2$ for all $n \ge 2$, the positive root of this quadratic is strictly less than $\frac{(15n - 6) + (15n - 5)}{2} = 15n - 5.5$. Therefore $3 \le k \le 15n - 6$, contradicting $k \ge 15n - 5$. Thus, $\chi_{lat}(Sp((2n - 1)^{[k]})) = 3$. This completes the proof.
\end{proof}

\nt We conclude Section~2 with a direct consequence of Theorem~\ref{thm-GVK1}(b) applied to all the graphs constructed in Section~2 with local antimagic total chromatic number~$3$.

\begin{theorem}\label{thm-join}
If $G$ is any tripartite graph constructed in Section~2, or $G = Sp((2n - 1)^{[k]})$ with $n \ge 2$ and $k \ge 15n - 5$, then $\chi_{la}(G \vee K_1) = 4$.
\end{theorem}

\begin{proof}
By Theorems~\ref{thm-G_m(k,n)}, \ref{thm-C(k;a,b)}, and~\ref{thm-spider}, every such graph $G$ of order $p$ and size $q$ satisfies $\chi_{lat}(G) = 3$, and the constructed local antimagic total $3$-coloring $g : V(G) \cup E(G) \to [1, p + q]$ assigns the smallest $q$ integers $[1, q]$ to $E(G)$ and the largest $p$ integers $[q + 1, p + q]$ to $V(G)$, inducing three distinct vertex weights $W_1, W_2, W_3$.

\ms\nt Observe that in every case, $n \ge 2$, $k \ge 3$, the size is $q = (2n - 1)k$, and the order $p$ is either $(2n - 1)k$ (in Theorems~\ref{thm-G_m(k,n)} and~\ref{thm-C(k;a,b)}) or $(2n - 1)k + 1$ (in Theorem~\ref{thm-spider}). Thus, $p \ge (2n - 1)k \ge 9$ in all cases. Substituting $q = (2n - 1)k$ and $p \ge (2n - 1)k$ into the sum of the $p$ largest labels $[q + 1, p + q]$ gives
\begin{align*}
\sum_{v \in V(G)} g(v) &= \sum_{j = q + 1}^{p + q} j = pq + \frac{p(p + 1)}{2} \\
&\ge (2n - 1)^2 k^2 + \frac{(2n - 1)k\bigl((2n - 1)k + 1\bigr)}{2} \\
&= \frac{3(2n - 1)^2 k^2 + (2n - 1)k}{2}.
\end{align*}

\ms\nt Meanwhile, in all cases $W_1 = (5n - 3)k + 1$, $W_2 = (5n - 2)k + 2$, and
\[
W_3 \le (5n - 3)k + 1 + \frac{k(k + 1)}{2} = \frac{k^2 + (10n - 5)k + 2}{2}
\]
(with equality attained in Theorem~\ref{thm-G_m(k,n)} when $m = 1$, and in Theorem~\ref{thm-spider}). Since $n \ge 2$ and $k \ge 3$, we have $\max\{W_1, W_2, W_3\} = \frac{k^2 + (10n - 5)k + 2}{2}$. Using $k^2 \ge 3k$ and $n \ge 2$, we obtain
\begin{align*}
\sum_{v \in V(G)} g(v) - \max\{W_1, W_2, W_3\}
&\ge \frac{\bigl(12n^2 - 12n + 2\bigr)k^2 - (8n - 4)k - 2}{2} \\
&\ge \frac{\bigl(36n^2 - 44n + 10\bigr)k - 2}{2} \\
&= \bigl((18n + 14)(n - 2) + 33\bigr)k - 1 \ge 98 > 0.
\end{align*}
Therefore, $\sum_{v \in V(G)} g(v) > \max\{W_1, W_2, W_3\}$, so $\sum_{v \in V(G)} g(v) \ne w_g(u)$ for every $u \in V(G)$. By Theorem~\ref{thm-GVK1}(b), we conclude that $\chi_{la}(G \vee K_1) = \chi_{lat}(G) + 1 = 4$.
\end{proof}

\section{Conclusions and Open Problems}

In this paper, we adapted the partial initial labeling framework on disjoint copies of $P_{2n}$ from~\cite{Lau-Part1} by leaving designated path endpoints unmerged to construct several infinite families of connected and disconnected graphs with pendant vertices having local antimagic total chromatic number~$3$ (and at most~$3$ in the bipartite cases). In particular, these include infinite families of (disconnected) one-point unions of odd cycles and paths, such as tadpole graphs and disjoint unions of an odd cycle with isomorphic tadpole graphs (Corollary~\ref{cor-tadpole}), unicyclic graphs with multiple pendant paths at non-uniform odd intervals around a cycle (Corollary~\ref{cor-cyclic-hairy}), generalized hairy cycles $C(k; a, b)$ for odd $k, a \ge 3$ and even $b \ge 2$ (Theorem~\ref{thm-C(k;a,b)}), and regular spider graphs $Sp((2n - 1)^{[k]})$ for $n \ge 2$ and $k \ge 15n - 5$ (Theorem~\ref{thm-spider}). Furthermore, in Theorem~\ref{thm-join}, we applied Theorem~\ref{thm-GVK1}(b) to show that for every graph $G$ with $\chi_{lat}(G) = 3$ obtained in Section~2, the join $G \vee K_1$ satisfies $\chi_{la}(G \vee K_1) = 4$.

\ms\nt Several natural open problems and conjectures arise directly from our constructions and bounds. First, in Theorem~\ref{thm-G_m(k,n)} and Corollary~\ref{cor-cyclic-hairy} (when $m$ is even), every bipartite graph $G \in \mathcal{G}_m(k, n)$ is a (connected or disconnected) unicyclic graph with pendant vertices—consisting of one or more even cycles with attached trees—and satisfies $2 \le \chi_{lat}(G) \le 3$. While trees such as paths $P_n$ ($n \ne 4$) and stars $Sp(1^{[m]})$ are known to have $\chi_{lat}(G) = 2$~\cite{Lau+K+S,Lau-JCMCC}, little is known about when adding an even cycle or attaching pendant paths forces $\chi_{lat}(G) = 3$. This motivates the following problem:

\begin{problem}
Determine necessary and sufficient conditions for a (connected or disconnected) unicyclic bipartite graph $G$ with pendant vertices—and in particular, the bipartite graphs in $\mathcal{G}_m(k, n)$ from Theorem~\ref{thm-G_m(k,n)} and Corollary~\ref{cor-cyclic-hairy}—to satisfy $\chi_{lat}(G) = 2$ versus $\chi_{lat}(G) = 3$.
\end{problem}

\nt Second, observe that Theorem~\ref{thm-G_m(k,n)} and Corollary~\ref{cor-cyclic-hairy} explicitly exclude the case $k = 2m$ ($m \ge 2$). Note that when $k = 2m$, the conditions $2m \mid k(k+1)$ and $k \ge 2m - 1$ are both satisfied (for example, $[1, 2m]$ partitions into the $m$ pairs $A_\alpha = \{\alpha, 2m + 1 - \alpha\}$ for $1 \le \alpha \le m$, each summing to $2m + 1 = k + 1$), so the corresponding family $\mathcal{G}_m(2m, n)$ of graphs is well-defined. In particular, taking $s_\alpha = 2$ and $r_{\alpha+1} = n$ for all $1 \le \alpha \le m$ in Corollary~\ref{cor-cyclic-hairy} yields unicyclic graphs in which each of the $m$ attachment vertices $x_\alpha$ carries a single pendant path of length $2n - 1$ at odd cycle intervals $2r_{\alpha+1} - 1$. Under our initial labeling $g$, however, $k = 2m$ yields $W_3 = W_1 + k + 1 = W_2$, which violates the local antimagic condition. This leaves the following open problem:

\begin{problem}
For integers $m \ge 2$ and $n \ge 2$, determine $\chi_{lat}(G)$ for graphs $G \in \mathcal{G}_m(2m, n)$, and in particular when $G$ is non-bipartite (such as when $m \ge 3$ is odd in the cyclic construction of Corollary~\ref{cor-cyclic-hairy} with $k = 2m$).
\end{problem}

\nt Third, recall that $C(k; a, b)$ is obtained from the cycle $C_{ka}$ by attaching a pendant path $P_{b+1}$ to every $a$-th vertex around the cycle. Theorem~\ref{thm-C(k;a,b)} settles $\chi_{lat}(C(k; a, b)) = 3$ for odd $k, a \ge 3$, and even $b \ge 2$, while Corollary~\ref{cor-cyclic-hairy} covers multi-path unicyclic graphs with non-uniform odd distances between attachment vertices.

\begin{problem}
Determine $\chi_{lat}(C(k; a, b))$ for general integers $k \ge 3$ and $a, b \ge 1$, particularly when $(k, a, b)$ is not of the form $(\text{odd}, \text{odd}, \text{even})$. More generally, determine $\chi_{lat}(G)$ for any unicyclic graph $G$ obtained by attaching pendant paths to a cycle.
\end{problem}

\nt Fourth, unlike the Eulerian tripartite graphs studied in~\cite{Lau-Part1}, the tripartite graphs constructed in Section~2 have minimum degree~$1$ and therefore do not admit the uniform weight-shift edge-deletion argument used in~\cite{Lau-Part1}.

\begin{problem}
For each tripartite graph $G$ in Section~2 and an edge $e \in E(G)$ of label~$1$, determine $\chi_{lat}(G - e)$.
\end{problem}

\nt Fifth, in Theorem~\ref{thm-spider}, we proved that $\chi_{lat}(Sp((2n - 1)^{[k]})) = 3$ whenever $n \ge 2$ and $k \ge 15n - 5$, extending the complete determination for $Sp(2^{[k]})$ in~\cite[Theorem 2.1]{Lau-JCMCC}. Note that many spider graphs of $d \ge 3$ legs are known to have the smallest possible local antimagic chromatic number $d + 1$~\cite{Lau+S+S}.

\begin{problem}
Determine the exact value of $\chi_{lat}(Sp((2n - 1)^{[k]}))$ for $3 \le k \le 15n - 6$. More generally, determine $\chi_{lat}(Sp(a^{[k]}))$ for even leg lengths $a \ge 4$.
\end{problem}

\nt Finally, observe from the proof of Theorem~\ref{thm-G_m(k,n)} that for both $m = 1$ and $m > 1$, our construction produces infinitely many connected unicyclic tripartite graphs $G$ with $\chi_{lat}(G) = 3$. Specifically, when $v_1$ is merged with a vertex $v_{i_1, 2r_1-1} \in M$ inside $T_1$ ($i_1 \in A_1$) to form an odd cycle $C_{2r_1-1}$, and for $m > 1$ each remaining core vertex $v_\alpha$ ($2 \le \alpha \le m$) is merged into a vertex of the component containing $T_1$, the resulting graph $G$ is a connected unicyclic tripartite graph (obtained from an odd cycle by identifying one or more of its vertices with vertices of disjoint trees) satisfying $\chi_{lat}(G) = 3$; similarly, partitioning the merges into $c \ge 2$ components yields disjoint unions of such unicyclic tripartite graphs with $\chi_{lat}(G) = 3$. This motivates the following conjecture:

\begin{conjecture}
Every connected unicyclic tripartite graph $G$ satisfies $\chi_{lat}(G) = 3$. More generally, if $G$ is a disjoint union of finitely many connected unicyclic tripartite graphs, then $\chi_{lat}(G) = 3$.
\end{conjecture}

\nt Motivated by Theorem~\ref{thm-spider} as well as our constructions of disconnected tripartite graphs with pendant vertices in Theorem~\ref{thm-G_m(k,n)} and Corollary~\ref{cor-tadpole}, we conclude with the following two conjectures:

\begin{conjecture}
For every integer $a \ge 3$, there exists a positive integer $k_0(a)$ such that $\chi_{lat}(Sp(a^{[k]})) = 3$ for all $k \ge k_0(a)$. Moreover, when $a = 2n - 1 \ge 3$, we have $\chi_{lat}(Sp((2n - 1)^{[k]})) = 2$ for at most finitely many $k$ (with $k_0(2n - 1) \le 15n - 5$).
\end{conjecture}

\begin{conjecture}
For every integer $c \ge 1$, every integer $\mu \ge c$, and every integer $\ell \ge 1$, there exist infinitely many $c$-component tripartite graphs $G$ having $\ell$ pendant vertices and cyclomatic number $\mu$ (that is, $|E(G)| - |V(G)| + c = \mu$) such that $\chi_{lat}(G) = 3$.
\end{conjecture}

%\section*{Acknowledgments}
%The author is grateful to the anonymous referee for carefully reading the manuscript and providing valuable comments and corrections that significantly improved the accuracy and presentation of this paper.

\section*{Declarations}
\noindent\textbf{Funding:} The author received no financial support for the research, authorship, or publication of this article.

\noindent\textbf{Conflict of Interest:} The author declares no conflict of interest.

\noindent\textbf{Use of AI-Assisted Technologies:} During the preparation of this manuscript, the author used Google Gemini for suggestions in structuring parts of the proofs of Theorem~\ref{thm-spider} and Theorem~\ref{thm-join}, and for language polishing. After using this tool, the author independently verified all mathematical derivations and takes full responsibility for the content of the publication.

\end{document}